\documentclass[12pt,a4paper,final]{amsart}
\usepackage{version}
\usepackage[notcite,notref]{showkeys}
\usepackage{amsmath,amsthm,amssymb,latexsym,epsfig,graphicx,subfigure}
\numberwithin{equation}{section}

\newtheorem{thm}{Theorem}[section]
\newtheorem{lm}[thm]{Lemma}
\newtheorem{example}[thm]{Example}

\newtheorem{cor}[thm]{Corollary}

\theoremstyle{definition}
\newtheorem{df}[thm]{Definition}
\theoremstyle{definition}

\newcommand{\Rn}{\mathbb{R}^{n}}
\newcommand{\Pn}{\mathbb{P}^{n}}
\newcommand{\p}{\mathbb{P}}

\newcommand{\R}{\mathbb{R}}
\newcommand{\Ho}{\mathbb{H}}

\renewcommand{\H}{\mathcal{H}}

\newcommand {\grtrsim} {\ {\raise-.5ex\hbox{$\buildrel>\over\sim$}}\ }
\newcommand{\e}{\varepsilon}

\newcommand{\khii}{\text{\lower -.4ex\hbox{$\chi$}}}

 \DeclareMathOperator{\diam}{d}
\DeclareMathOperator{\tanm}{Tan}

\newcommand{\restrict}{\begin{picture}(12,12)
                       \put(2,0){\line(1,0){8}}
                       \put(2,0){\line(0,1){8}}
                      \end{picture}}

\begin{document}
\title {Parabolic rectifiable and fractal sets}
\author{Pertti Mattila}

\footnote{This paper is based on the lectures I gave in the conferences Fractals and related fields V, Porquerolles, France, June 8-12, 2026, and Geometric measure theory: unraveling the structure of singularities, June 29 - July 3, 2026, Trento, Italy}


 \begin{abstract} 
This is mainly a survey on some parts of parabolic geometric measure theory. I shall discuss rectifiability and analogs of Marstrand's projection and density theorems.
\end{abstract}

\maketitle
{\small\tableofcontents}

\section{Introduction} I shall discuss some recent developments on geometric measure theory in the parabolic space $\Pn$, which is $\Rn\times\R$ equipped with the 'norm' $\|(x,t)\|=\sqrt{|x|^2+|t|}$. First some background. Parabolic Hausdorff measures have been used for a long time in connection of the heath equation: $\partial_tu(x,t)=\Delta_xu(x,t)$. This is natural due to the different scaling of the solutions in $x$ and $t$ variables. But more proper parabolic geometric measure theory was started by Hofmann, Lewis and Nystr\"om in \cite{HLN03} in the context of uniform (quantitative) rectifiability. Since then many people have contributed to this theory,  
%including Bortz, Hoffman, Jaye, Luna Garcia, Martell, Mateu, Prat, Tolsa
see, for example, \cite{BHMN25}, \cite{HJ25}, \cite{MPT22}, \cite{BGHH26}, \cite{Koi26},  and the references given there. Beginning with the fundamental work of David and Semmes in the 1990s, see \cite{DS93}, the Euclidean uniform rectifiability has been developed by many mathematicians with applications and connections to harmonic analysis, parabolic PDEs and others. Presently, large part of David-Semmes theory and its applications and connections have been established in the parabolic setting. But in this survey I shall concentrate on the more recent work on classical, qualitative, Besicovitch-Federer rectifiability in the parabolic space. At the end of Section \ref{parrect} I shall discuss briefly relations of the Hofmann et al theory to the main topic of this paper.

In the second half of the paper I shall discuss recent work on parabolic fractal geometry, where integral dimensional sets play no particular role. Namely, I shall present parabolic versions of Marstrand's projection. This is based on the joint work with Terence Harris \cite{HM26}. I shall also mention the analogue of Marstrand's density theorems, due to Chousionis and Tyson \cite{CT15}.

\section{The parabolic space $\Pn$}
Let $\|\cdot\|$ be the parabolic 'norm',
$$\|(x,t)\|=\sqrt{|x|^2+|t|},$$
in $\Pn=\Rn\times\R$ and $d$ the corresponding metric $d(p,q)=\|p-q\|$. Here, and later, $|x|$ is the Euclidean norm of $x$. 
Except possibly for one exception, namely, the part (4) of Theorem \ref{rect-par}, the results mentioned in this paper are valid for other commonly used metrics, too, for example the ones induced by $\|(x,t)\|=(|x|^4+|t|^2)^{1/4}, \|(x,t)\|=|x|+\sqrt{|t|}$ and $\|(x,t)\|=\max\{|x|,\sqrt{|t|}\}$.

We denote by $d(A)$ the parabolic diameter of $A$ and by $d_E(A)$ its Euclidean diameter. Similarly,  $d(x,A)$ and $d_E(x,A)$ are the distances from a point $x$ to a set $A$. The subscript $E$ will always refer to the Euclidean metric.

Let $\mathcal L^n$ be the Lebesgue measure in the Euclidean $n$-space $\Rn, n\geq 1.$ For $s>0$ the $s$-dimensional Hausdorff measure $\H^s$ in $\Pn$  is defined by

$$\H^s(A)=\lim_{\delta\to 0}\inf\{\sum_{i=1}^{\infty}d(B_i)^s: A\subset \bigcup_{i=1}^{\infty}B_i, d(B_i)<\delta\}.$$

Let $\dim$ be the parabolic Hausdorff dimension:

$$\dim A=\inf\{s:\H^s(A)=0\}=\sup\{s:\H^s(A)>0\}.$$

We denote by $G(n+1,m)$ the Grassmannian of linear $m$-dimensional subspaces of $\R^{n+1}$. For $0<m\leq n$ let $H(n,m)$ be the set of linear $m$-dimensional subspaces of $H_n=\Rn\times\{0\}\subset\Pn$, the horizontal subspaces. For $1<m\leq n+1$ let $V(n,m)$ be the set of linear $(m-1)$-dimensional subspaces of $\Pn$ containing $T_n=\{0\}\times\R$, the vertical subspaces. Then $V(n,m)$ consists of the orthogonal complements $V^{\perp}$ of the horizontal subspaces $V$. We also set $P(n,m)=H(n,m)\cup V(n,m)$. Then $P(n,1)=H(n,1)$ and $P(n,n+1)=V(n,n+1)$. 

We have $\dim V=m$ for $V\in P(n,m)$. Moreover, $\dim V=m+1$ for $V\in G(n+1,m)\setminus H(n,m)$.
 
%In particular, the validity of the statements of Theorem \ref{main} is independent of the metrics as long as they are bilipschitz equivalent.

The dilations $\delta_r, r>0$, are defined by 
$$\delta_r(x,t)=(rx,r^2t),\ (x,t)\in \Pn.$$
Then
$$d(\delta_r(p),\delta_r(q))=rd(p,q),\ p,q\in \Pn.$$

It is easy to check that for a linear subspace  $V$ of $\Rn$, $V\in P(n,m)$ if and only if $\dim V=m$ and $\delta_r(V)=V$ for $r>0$. Thus, in accordance with the terminology of general metric groups, the members of $P(n,m)$ are called homogeneous. Moreover, for any $V\in G(n,m)$ the blow-ups $\delta_r(V)$ converge to some homogeneous plane as $r\to 0$.

The \emph{upper and lower $s$-densities} of $A\subset \Pn$ at $p\in\Pn$ are defined by

$$\Theta^{\ast s}(A,p)=\limsup_{r\to 0}(2r)^{-s}\mathcal H^s(A\cap B(p,r)),$$ 
$$\Theta_{\ast}^s(A,p)=\liminf_{r\to 0}(2r)^{-s}\mathcal H^s(A\cap B(p,r)).$$ 
%If these agree, we define the \emph{$s$-density} $\Theta^{s}(A,p)$ as their common value.

\begin{thm}\label{dens} If $A\subset\Pn$ is $\H^s$ measurable and $\mathcal H^s(A)<\infty$, then
\begin{itemize}
\item[(1)] $2^{-s}\leq\Theta^{\ast s}(A,p)\leq 1$ for $\mathcal H^s$ almost all $p\in A,$
\item[(2)] $\Theta^{\ast s}(A,p)=0$ for $\mathcal H^s$ almost all $p\in \Pn\setminus A.$\end{itemize}
\end{thm} 

For the proof, see \cite{Fed69}, 2.1019(2),(4),(5), also the proofs of \cite{EG92}, Section 2.3, work in general metric spaces.

We shall denote by $f_{\#}\mu$ the push-forward of a measure $\mu$  under a map  $f: f_{\#}\mu(A)= \mu(f^{-1}(A))$. The restriction of $\mu$ to a set $A$, $\mu\restrict A$, is defined by $\mu\restrict A(B)=\mu(A\cap B)$. 
%The notation $\ll$ stands for absolute continuity. The support of a measure $\mu$ is denoted by $\spt\mu$. The closure of a set $A$ is $\overline{A}$.

By the notation $a\lesssim b$ we mean that $a\leq Cb$ for some constant $C$. The dependence of $C$, if not denoted explicitly, should be clear from the context.

\section{Parabolic rectifiability}\label{parrect}

As mentioned in the introduction, I shall not survey here the more extensively studied parabolic uniform rectifiability. Below I shall only discuss its relation to the LG rectifiability defined below.

Let us first recall the Euclidean rectifiability. The foundations were laid by 
Besicovitch for $m=1, n=2$ in the 1920-1930s and by Federer in 1947 for general $m,n$, see \cite{Fed69}, \cite{Mat95} or \cite{Mat23}.

We say that $G\subset\R^n$ is an $m$-Lipschitz graph if there are $V\in G(n,m)$ and a Lipschitz function $g:B\to V^{\perp}, B\subset V,$ such that 
$$G=\{x+g(x):x\in B\}.$$
\begin{df}
A set $A\subset\R^n$ is called $m$-rectifiable, if there are $m$-Lipschitz graphs $G_i$ such that
$$\mathcal H_E^m(A\setminus\bigcup_{i=1}^{\infty}G_i)=0.$$
\end{df}
Recall that the subscript $E$ refers to the  Euclidean metric.

For $m=1, n=2$ the following theorem was proved by Besicovitch in the 1920-30s. For general $m,n$ the equivalence of (1), (2) and (3) was proved by Federer in 1947, (4) was proved by Preiss in \cite{Pre87}. Besicovitch and Federer also proved the important characterization of rectifiability in terms of orthogonal projections, but I don't include it here, since I have nothing to say about it in the parabolic case.

\begin{thm}\label{rect-euc}
Let $A\subset\R^n$ be $\mathcal H^m_E$ measurable with $\mathcal H^m_E(A)<\infty.$ Then the following are equivalent:
\begin{itemize}
    \item[(1)] $A$ is $m$-rectifiable.
    \item[(2)] there are $m$-dimensional $C^1$ graphs $G_i$ such that
$$\mathcal H_E^m(A\setminus\bigcup_{i=1}^{\infty}G_i)=0.$$
    \item[(3)] $A$ has an approximate tangent $m$-plane at $\mathcal H^m_E$ almost all of its points.
    \item[(4)]  
    $$0<\lim_{r\to 0}r^{-m}\mathcal H^m_E(A\cap B_E(x,r))<\infty$$
    exists for $\mathcal H^m_E$ almost all $x\in A$.
  %  \item[(5)] if $B\subset A$ has $\mathcal H^m_E(B)>0$, then $\mathcal H^m_E(P_V(B))>0$ for almost all $V\in G(n,m), P_V:\R^n\to V$ orthogonal projection.
\end{itemize}
\end{thm}

Here $V\in G(n,m)$ is an approximate tangent plane of $A$ at $x$ if for every $s>0$,
$$\lim r^{-m}\mathcal H^m_E(A\cap B_E(x,r)\setminus \{y\in \Rn:d_E(y-x,V)<sr\})=0.$$

Next I present the parabolic version of Theorem \ref{rect-euc}. First the required parabolic concepts. For approximate tangent planes we only need to change the metric. But now, for small $s$, as compared to the corresponding Euclidean ones, the cones $\{q:d(q-p,V)< r\}$ are much thinner, if $V\in H(n,m)$, and much wider, if $V\in V(n,m)$.

\begin{df}\label{m-apprtan}
A plane $V\in P(n,m)$ is an \emph{approximate tangent $m$-plane}  of a set $A\subset\Pn$ at a point $p\in\Pn$ if for every $s>0$,
$$\lim_{r\to 0}r^{-m}\H^m(A\cap B(p,r)\setminus \{q\in \p^n:d(q-p,V)<s\})=0.$$
\end{df} 

We have here restricted to the homogeneous planes, but we also have a characterization with general planes, see Corollary \ref{cor2}.

We say that $G\subset \mathbb{P}^n$ is a parabolic $m$-Lipschitz graph over $V\in P(n,m)$ if  
$$G=\{(x+g(x): x\in B\},\ g:B\to V^{\perp},\ B\subset V\in P(n,m),$$
where $g$ is a parabolic Lipschitz function. Then $g$ is Euclidean Lipschitz, if $V\in H(n,m)$, but only Euclidean H\"older with exponent $1/2$, if $V\in V(n,m)$.

Let Lip$(G)$ be the parabolic Lipschitz constant of $g$.

\begin{df} A set $A\subset \mathbb{P}^n$ is LG $m$-rectifiable if for every $\epsilon >0$ there are parabolic $m$-Lipschitz graphs $G_i$ such that Lip$(G_i)<\epsilon$ and 
$$\mathcal H^m(A\setminus\bigcup_{i=1}^{\infty}G_i)=0.$$
\end{df}

Instead of LG (referring to Lipschitz graphs) rectifiable we might use the term parabolic rectifiable. But I don't want do it, since there is also the different notion of rectifiability based on regular Lipschitz graphs, see the end of this section.

Recall that $H_n=\{(x,0):x\in\R^n\}$.

 \begin{df}
Let $B\subset V\in P(n,m)$ and $g:B\to V^{\perp}$. We say that $g$ is \emph{parabolically differentiable} at $p\in B$ if there is a linear map 
$\Lambda_p:V\cap H_n\to V^{\perp}$ such that with $p=(x,t), q=(y,u)$,
\begin{equation}\label{paradiffeq}
\lim_{q\to p,q\in B,q\neq p}\|g(q)-g(p)-\Lambda_p(y-x)\|/\|q-p\|=0.\end{equation}
We say that $g$ is \emph{continuously parabolically differentiable}, denoted $C^1$, if the map $p\mapsto\Lambda_p, p\in A,$ is continuous. Then $G_g$ is called an $m-C^1$ graph over $V$.
\end{df}   

Notice that, even when $V\in V(n,m)$, the map only depends on the horizontal coordinates. It is not necessary to require this, since if $\Lambda_p:V\to V^{\perp}$ satisfies \eqref{paradiffeq}, then also $(x,t)\mapsto \Lambda_p(x,0)$ does.

In the following theorem the equivalence of (1), (2) and (3) was proved in \cite{Mat22} and of (4) by Merlo, Mourgoglou, Puliatti in \cite{MMP26}:

\begin{thm}\label{rect-par}
Let $A\subset\R^n$ be $\mathcal H^m$ measurable with $\mathcal H^m(A)<\infty.$ Then the following are equivalent:
\begin{itemize}
    \item[(1)] $A$ is LG $m$-rectifiable.
    \item[(2)] there are parabolic $m-C^1$ graphs $G_i$ such that
$$\mathcal H^m(A\setminus\bigcup_{i=1}^{\infty}G_i)=0.$$
    \item[(3)] $A$ has an approximate tangent $m$-plane $V_p\in P(n,m)$ at $\mathcal H^m$ almost all $p\in A$.
    
    When $m=n+1$ these are equivalent with
    \item[(4)] 
    $$0<\lim_{r\to 0}r^{-n-1}\mathcal H^{n+1}(B(p,r))<\infty$$
    exists for $\mathcal H^{n+1}$ almost all $x\in A$.
\end{itemize}
\end{thm}

The proof that (2) implies (1) is rather easy. The proof that (1) implies (2) is based on the following Rademacher type theorem, \cite[Theorem 5.2]{Mat22}:

\begin{thm}\label{rade}
    If $G_g$ is a parabolic Lipschitz graph and LG rectifiable, then $g$ is almost everywhere parabolically differentiable.
\end{thm}

The equivalence of (1) and (3) follow by similar, but slightly more complicated, geometric arguments as in the Euclidean case. 
%As in the Euclidean case, there is also a characterization in terms of tangent measures, but I skip it here.

For (4), the essential case is $(4) \implies (1)$, which is the deepest part of Theorem \ref{rect-par}. On one hand, it is based on Preiss's deep Euclidean ideas. But these rely very much on inner products, which are not available here. Merlo got around that in the Heisenberg group in \cite{Mer22} and \cite{Mer23}. His methods play a central role for the proof on Theorem \ref{rect-par}, but many completely new ideas are also required.

I shall still give characterizations in terms of tangent measures. In the Euclidean spaces they were introduced by Preiss in \cite{Pre87} to solve the density characterization of rectifiability. 

Define

$$T_{a,r}(p)=\delta_{1/r}(p-a),\ p,a\in\Pn, r>0.$$

So $T_{a,r}$ blows up the ball $B(a,r)$ to the unit ball. Now we also blow up measures.

\begin{df}
Let $\mu$ be a Radon measure on $\Pn$. A non-zero Radon measure $\nu$ is called a \emph{tangent measure} of $\mu$ at $a\in\Pn$ if there are sequences $(c_i)$ and $(r_i)$ of positive numbers such that $r_i\to 0$ and $c_iT_{a,r_i\#}\mu\to\nu$ weakly. We denote the set of tangent measures of $\mu$ at $a$ by $\tanm(\mu,a)$.
\end{df}

Tangent measures tell us how the measure looks locally.

We shall call the measures $c\H^m\restrict V, V\in P(n,m), 0<c<\infty$, $m$-flat.

\begin{thm}Let $A\subset\R^n$ be $\mathcal H^m$ measurable with $\mathcal H^m(A)<\infty.$ Then 
\begin{itemize}
    \item[(1)] $A$ is LG $m$-rectifiable if and only if for $\H^m$ almost all $a\in A$\ there is an $m$-flat measure $\lambda_a$ such that $\tanm(\H^m\restrict A,a)=\{c\lambda_a: 0<c<\infty\}$.
    \item[(2)] Suppose in addition that $\Theta_{\ast}^m(A,p)>0$ for $\H^m$ almost all $a\in A$. Then $A$ is LG $m$-rectifiable if and only if for $\H^m$ almost all $a\in A$\ all measures in $\tanm(\H^m\restrict A,a)$ are $m$-flat.
    \end{itemize}
\end{thm}
 
Preiss constructed in \cite[5.8-9]{Pre87} an example in Euclidean spaces showing that (2) is false without the lower density assumption.

Notice the difference between (1) and (2): (1) says that around a typical point the set looks like one homogeneous plane at all small scales, while (2) allows the plane depend on the scale. (1), proved in \cite{Mat22}, is essentially a reformulation of the equivalence of (1) and (3) in Theorem \ref{rect-par}. (2) is much deeper. It was proved in \cite{MMP26} and it plays a crucial role in the proof of the part (4) of Theorem \ref{rect-par}.

We can define approximate tangent planes for general planes as we did before for homogeneous planes. Let $G_p(n+1,m)$ be the parabolic Grassmannian, that is, $V\in G(n+1,l)$ belongs to $G_p(n+1,m)$ if $\dim V=m$. This means that $V\in G(n+1,m)$, in case $V\subset H_n$, and $V\in G(n+1,m-1)$, in case $V\not\subset H_n$. 

\begin{df}\label{m-apprtan1}
A plane $V\in G_p(n+1,m)$ is an \emph{approximate tangent $m$-plane}  of a set $A\subset\Pn$ at a point $p\in\Pn$ if 
%$\Theta^{\ast m}(E,a)>0$ and
for every $s>0$,
$$\lim_{r\to 0}r^{-m}\H^m(A\cap B(p,r)\setminus \{q\in \p^n:d(q-p,V)<s\})=0.$$
\end{df}

We can replace the homogeneous subspaces in Theorem \ref{rect-par} by general planes: It is easy to check that for any $V\in G(n+1,m)$ the blow-ups $\delta_r(V)$ converge to some homogeneous plane as $r\to 0$. This indicates, and we shall check this below, that in a generic point, if $A$ has an approximate tangent plane in $G_p(n+1,m)$ it also has one in $P(n,m)$. Hence we can characterize rectifiability with general planes. Let us check the details. Below $H_n=\Rn\times\{0\}$ and $T_n=\{0\}\times\Rn$, as before.

\begin{lm}\label{tanincl} Let $V\in G(n+1,m-1), V\not\subset H_n$. Then for every $\e>0$ there is $\delta>0$ such that 
$$d(p,V\cap H_n+T_n) \leq \e\|p\|\ \text{when}\ p\in V, \|p\| \leq \delta.$$
\end{lm}

\begin{proof}
Write $V=V\cap H_n + L$, where $L\in G(n+1,1)$ is orthogonal to $V\cap H_n$. Then there is $C$ such that $|x|\leq C|t|$ for all $(x,t)\in L$. 
%It is enough to check this when $|(x,t)|=1$. If the claim is false, there are $(x_i,t_i)\in W$ with $|(x_i,t_i)|=1$ and $|t_i|/|x_i|\to 0$. Then some subsequence converges to $(x,0)\in L$. As $L\neq T$,  $x\neq 0$. This is impossible since $L\cap H=\emptyset$.

Let $ p=v+w\in V, v=(v,0)\in V\cap H_n, w=(x,t)\in L.$ Then
\begin{align*}
&d(p,V\cap H_n+T_n) \leq \|p-(v,t)\|=\|(v+x,t)-(v,t)\|\\ 
&= |x| \leq C|t| \leq\e\sqrt{|t|} \leq\e\|p\|,\end{align*}
if $\sqrt{|t|}\leq \e/C,$ which is true if $\|p\|\leq \e/C.$
\end{proof}

\begin{lm}\label{apptan}
 %et $A\subset \Pn$be $\H^m$ measurable and $\mathcal H^m(A)<\infty$. 
 %Then for  $\H^m$ almost all $p\in A$, 
 If $V\in G_p(n+1,m), V\not\subset H_n,$ is an approximate tangent $m$-plane of $A\subset \Pn$ at $p$, then also  $V\cap H_n +T_n\in P(n,m)$ is an approximate tangent $m$-plane of $A$ at $p$.
\end{lm}

\begin{proof}
%Let $p\in A$ be such that 
%$$\lim_{r\to 0}r^{-m}\H^m(A\cap B(p,r)\setminus \{q\in :d(q-p,V)<s\}).$$
%\eqref{apptaneq} holds. 
Let $0<s<1$ 
and $W=V\cap H_n+T_n$. By Lemma \ref{tanincl}, there is $\delta>0$ such that 
$d(v,W) \leq (s/3)\|v\|$ when $v\in V, \|v\| \leq \delta.$ 
Let $q\in B(p,\delta/2), d(q-p,V)<(s/3)\|q-p\|$ and $v\in V$ such that $\|v-q+p\|<(s/3)\|q-p\|$. Then 
$$\|v\|\leq\|v-q+p\|+\|q-p\| \leq (s/3+1)\|q-p\|<2\|q-p\|,$$
whence $\|v\|<\delta$ . It follows that
\begin{align*}
&d(q-p,W) \leq d(q-p,v) + d(v,W) < (s/3)\|q-p\| + (s/3)\|v\|\\
&<(s/3)(1+2)\|q-p\|= s\|q-p\|.
\end{align*}
Hence 
\begin{align*}
&\{q\in B(p,\delta/2): d(q-p,W) > s\|q-p\|\}\\
&\subset\{q\in B(p,\delta/2): d(q-p,V) > (s/3)\|q-p\|\}.
\end{align*}
The lemma follows from this and Definition \ref{m-apprtan1}.
\end{proof}

\begin{cor}\label{cor2}
Let $A\subset \Pn$ be $\H^m$ measurable and $\mathcal H^m(A)<\infty$. Then $A$ is LG $m$-rectifiable if and only if $A$ has an approximate tangent $m$-plane $V\in G_p(n+1,m)$ at $\H^m$ almost all of its points.
\end{cor}

%Since any $V\in G(n,m)$ is its own approximate tangent plane at all of its points, we don't have the almost everywhere uniqueness that we had when allowed only homogeneous approximate tangent planes. But maybe, in this generality, our definition is not the correct one. Following Federer, see \cite[3.1.2, 3.2.16]{Fed47}, we can define the tangent cone of $E$ at $a, Tan(E,a),$ to be the set of points $v \in\Pn$ such that for every $\e>0$ there exist $p\in E$ and $r>0$ such that $\|p-a\|<\e$ and $\|\delta_r(p-a)-v\|<\e$. Denote this cone by $Tan(E,a)$. It is clearly invariant under dilations and it agrees with Definition \ref{m-apprtan} if $V$ is invariant under dilations. The approximate tangent $m$-cone of $E$ at $a, apTan^m(E,a)$, is defined as the intersection of $Tan(F,a)$ over all $F\subset\Pn$ for which $\Theta^{\ast m}(E\setminus F,a)=0$. Again, this is invariant under dilations. Thus, if $apTan^m(E,a)\in G(n,m)$, then it belongs $P(n,m)$, and it is unique almost everywhere where this happens.
Next I discuss the Lipschitz graphs which are related to the uniform rectifiability of Hofmann, Lewis and Nystr\"om. 
Let us say that $f:\p^n\to\R$ is a \emph{regular parabolic Lipschitz function} if it is Lipschitz and its half derivative with respect to $t$ belongs to the parabolic BMO. The first condition means that there is a constant $L$ such that
\begin{equation}\label{paralip}
|f(x,t)-f(y,u)|\leq L(|x-y|+\sqrt{|t-u|})\ \text{for}\ (x,t),(y,u)\in \p^n.
\end{equation}
I don't define the latter condition, see \cite{DDH20}. But in \cite[Theorem 2.3]{DDH20} it is shown that if $f$ is a regular parabolic Lipschitz function, then 
\begin{equation}\label{paralip1}
\int\frac{|f(x,t)-f(x,u)|^2}{|t-u|^2}\,du<\infty\ \text{for almost all}\ (x,t)\in \p^n.
\end{equation}

\begin{lm}\label{rade1}
Suppose that $0<L<\infty, t\in \R$ and $f:\R\to\R,$ satisfies
\begin{equation*}
    |f(v)-f(u)|\leq L\sqrt{|v-u|}\ \text{for}\ u,v\in \R
\end{equation*}
and
\begin{equation*}
    \int\frac{|f(t)-f(u)|^2}{|t-u|^2}\,du<\infty.
\end{equation*}
Then  
\begin{equation}\label{paralip3}
\lim_{u\to t}\frac{|f(u)-f(t)|}{\sqrt{|u-t|}} = 0.
\end{equation}
\end{lm}

\begin{proof}
We may assume that $t=0$ and $f(0)=0$. If \eqref{paralip3} fails, there exist $\e>0$ and, say, a decreasing sequence 
$u_1>u_2>\dots>0$ such that $u_{i+1}< u_i/2, u_i\to 0,$ and $|f(u_i)|>\e\sqrt{|u_i|}.$ 

Let $\alpha=\e^2/4L^2$, which we may assume to be less than $1/2$. Then 
\begin{align*}
&|f(u)|\geq |f(u_i)|-|f(u)-f(u_i)|\\
&\geq\e\sqrt{|u_i|}-L\sqrt{|u-u_i|}
\geq (\e/2)\sqrt{|u_i|}\end{align*}
if $|u-u_i|<(\e^2/(4L^2))|u_i|=\alpha |u_i|$. Let 
$I_i=[u_i-\alpha u_i,u_i]$. Then $f(u)^2/u^2\geq \e^2/(4u_i)$ for $u\in I_i$. Hence, because the intervals $I_i$ are disjoint by the choice of $u_i$ and since $\alpha < 1/2$,
$$\infty>\int f(u)^2/u^2\,du\geq \sum_i\int_{I_i}f(u)^2/u^2\,du\geq \sum_i(\e^2/4)\alpha.$$
It follows that the sequence $(u_i)$ is finite, which is a contradiction and the lemma follows.
\end{proof}

Lemma \ref{rade1} tells us that in $\{0\}\times\R$, which is the only vertical hyperplane of $\p^1$, every regular parabolic Lipschitz function is almost everywhere parabolically differentiable (with parabolic derivative 0). To get the differentiability in $\p^{n-1}$ (or on vertical hyperplanes of $\p^n$) we could first apply the Euclidean Rademacher's theorem to get that for almost every $p=(x,t)\in\p^{n-1}$ there exists a linear map 
$\Lambda_p:\R^{n-1}\to\R$ such that 
\begin{equation}
\lim_{y\to x, y\neq x}\|f(y,t)-f(x,t)-\Lambda_p(y-x)\|/|y-x|=0.\end{equation}
Then we could apply Lemma \ref{rade1} to each $u\mapsto f(y,u)$. But to combine these to obtain \eqref{paradiffeq} one would need uniformity with respect to $y$, for which \eqref{paralip1} would not suffice. However, regular parabolic Lipschitz functions $f$ satisfy also the stronger estimates:
$$\frac{1}{\mathcal L^{n+1}(Q\times I)}\int_Q\int_I\int_I\frac{|f(x,t)-f(x,u)|^2}{|t-u|^2}\,du\,dt\,dx\lesssim 1$$
for all parabolic 'cubes' $Q\times I$, see \cite[Theorem 2.3]{DDH20}. Maybe even this is not equivalent to the BMO condition used in the definition, but I didn't try to find out. Anyway, using this estimate Orponen \cite{Orp21} proved the following Rademacher theorem:

\begin{thm}
If $f:\p^n\to\R$ is a regular parabolic Lipschitz function, it is almost everywhere parabolically differentiable.
\end{thm}

From this we get
 
\begin{cor}\label{paralipcor}
 If $g:V\to V^{\perp}, V\in V(n,n+1)$ and $G_g$ is a regular parabolic Lipschitz graph, then $G_g$ is LG $(n+1)$-rectifiable.   
\end{cor}

The converse is false, see \cite[Example 8.2]{Mat22}:

\begin{example}
There is a parabolic $(n+1)$-rectifiable set $A\subset \mathbb{P}^n$ such that $\mathcal H^{n+1}(A\cap G)=0$ for every regular parabolic $(n+1)$-Lipschitz graph $G$.
\end{example}

This again uses \eqref{paralip1}. So, if we call $A$ regular Lipschitz graph rectifiable provided almost of it can be covered with countably many regular parabolic Lipschitz graphs, then regular Lipschitz graph rectifiable sets are LG rectifiable, but the converse is false.
 
As mentioned earlier, the uniform rectifiability of Hofmann et al has many applications and connections to other areas of analysis. Recently Bortz, Gurung, Hidalgo-Palencia and Hyde \cite{BGHH26} and Koirala \cite{Koi26} characterized the qualitative regular Lipschitz graph rectifiability in terms of almost everywhere finiteness of a parabolic analogue of Jones square function. So this concept seems to be better suited for connections and applications to other parts of analysis than LG rectifiability. However, 
Lou and Workman \cite{LW26} proved the LG rectifiability of the Brakke flow, a mean curvature flow of varifold measures. But I don't know if here also one could have regular Lipschitz graph rectifiability. 

Rectifiability in Heisenberg groups $\Ho^n$ was 
started by Franchi, Serapioni and Serra Cassano in 2001, then further developed, for example, by Vittone, Le  Donne, Magnani, Merlo, Antonelli, and many others. Although $\p^n$ is a subgroup of $\Ho^n$ and there are many similarities in these theories, there also are many essential differences. 

\section{Comparison of Euclidean and parabolic Hausdorff dimensions}\label{dimcomp}

Immediately from the definition of the parabolic metric we get for any $p\in\p^n$ and $A\subset\p^n,$
\begin{equation}\label{distcomp}
|p|\leq\|p\|\leq 2 \sqrt{|p|},\ \diam_E(A)\leq \diam(A)\ \leq 2\sqrt{\diam_E(A)}.
\end{equation}

We have the following rather easy but sharp comparison result.

\begin{thm}\label{compthm}
Let $A\subset\p^n$. Then
\begin{equation}\label{comp1}
\dim_EA\leq \dim A\leq 2\dim_EA\ \text{if}\ \dim_EA\leq 1,\end{equation}
\begin{equation}\label{comp2} \dim_EA\leq \dim A\leq \dim_EA + 1\ \text{if}\ 1\leq \dim_EA\leq n,\end{equation}
\begin{equation}\label{comp3}  2\dim_EA-n\leq \dim A\leq \dim_EA+1\ \text{if}\ \ n\leq \dim_EA\leq n+1.
\end{equation}
\end{thm}

\begin{proof}
The first item and the left inequality of the second item follow immediately from \eqref{distcomp}. The right hand inequalities in \eqref{comp2} and \eqref{comp3} follow since any Euclidean ball with radius $r$ can be covered with roughly $1/r$ parabolic balls with radius $r$. Finally, the left hand inequality in \eqref{comp3} follows since any parabolic ball in $\p^n$ with radius $r$ can be covered with roughly $r^{-n}$ Euclidean balls with radius $r^2$. 
\end{proof}

Similar, but much more difficult, comparison results were proved by Balogh, Rickly and Serra Cassano in the first Heisenberg group, \cite{BRS}, and by Balogh, Tyson and Warhurst in general Carnot groups, \cite{BTW}.

\section{Parabolic Hausdorff dimension of projections}\label{Projections}

This section is based on the joint paper \cite{HM26} with Terence Harris.

For $V\in G(n,m)$ let $P_V:\Rn\to V$ be the orthogonal projection. Marstrand's projection theorem \cite{Mar54} tells us the following, see, for example, \cite{Mat95}:

\begin{thm}\label{Marstrand}
Let $A\subset \Rn$ be a Borel set.\\
(1) If $\dim_E A\leq m$, then $\dim_E P_V(A)=\dim_E A$ for almost all $V\in G(n,m)$.\\
(2) If $\dim_E A>m$, then $\mathcal L^m(P_V(A))>0$ for almost all $V\in G(n,m)$.%\\
\end{thm} 

 Next I discuss analogous results in the parabolic space $\p^n$. A natural setting is to consider projections onto homogeneous subspaces. For projections coming out of the group structure, this has been done recently in Heisenberg groups in many papers: \cite{BDFMT13}, \cite{BFMT12}, \cite{FH16}, \cite{FO23}, \cite{Har23}, \cite{Har25} and \cite{Har24}. In the parabolic case it turns out to be very easy. The main results of this section are for orthogonal projections onto general planes. Another possibility would be to investigate metric projections sending a point to the closest point in the plane. For homogeneous planes they are the same as orthogonal projections, but in general they have a more complicated expression. I have not studied this case.

First I give the results for projections onto homogeneous subspaces.They are  Lipschitz mappings and they do not increase the Hausdorff dimension.   Recall that $H_n=\Rn\times \{0\}$ is the horizontal hyperplane. Let $G(H_n,m)$ be the Grassmannian of the horizontal subspaces.

\begin{thm}\label{projhom1}
Let $A\subset \p^n$ be a Borel set. \\
(1) If $\dim A \leq m+2$, then $\dim P_V(A)\geq \dim A - 2$ for almost all $V\in G(H_n,m)$.\\
(2) If $\dim A > m+2$, then $\mathcal L^m(P_V(A))>0$ for almost all $V\in G(H_n,m)$.
\end{thm}

The vertical $m$-planes planes are given by $V_W=W+T, W\in G(H_n,m-1), T=\{(0,t):t\in\R\}$. Then $\dim V_W=m+1$.

\begin{thm}\label{projhom2}
Let $A\subset \p^n$ be a Borel set. 
\begin{itemize}
\item[(1)] If $\dim A \leq m$, then $\dim P_{V_W}(A) \geq \dim A$ for almost all $W\in G(H_n,m)$.
\item[(2)] If $m\leq\dim A  \leq n$, then $\dim P_{V_W}(A) \geq m$ for almost all $V\in G(H_n,m)$.
\item[(3)] If $\dim A \geq n$, then $\dim P_{V_W}(A) \geq \dim A+m-n$ for all $V \in G(H_n,m)$.
\end{itemize}
\end{thm}

Simple examples show that both of these theorems are sharp. The easy proofs use the Euclidean Theorem \ref{Marstrand}, the dimension comparison of Section \ref{dimcomp} and standard Euclidean methods.

Next I discuss how projections onto general planes $V\in G(n+1,m)$ change the parabolic Hausdorff dimension. In general, they are not Lipschitz mappings and they can increase the Hausdorff dimension. For example, $\dim W=m$ for $W\in G(H_n,m)$, but $\dim P_V(W)=m+1$ for almost all $V\in G(n+1,m)$.

For $n=2$ we have the complete result:

\begin{thm}\label{projn=2}
Let  $m=1$ or\ $2$\ and let $A\subset \p^2$ be a Borel set. 
\begin{itemize}
\item[(1)] If $\dim A \leq m+1$, then $\dim P_V(A) \geq \dim A$ for almost all $V\in G(3,m)$.
\item[(2)] If $\dim A  > m+1$, then $\mathcal L^m(P_V(A))>0$ for almost all $V\in G(3,m)$. 
\end{itemize}
\end{thm}

In general dimensions we have

\begin{thm}\label{projplanesint}
Let  $1\leq m \leq n$ and let $A\subset \p^n$ be a Borel set. 
\begin{itemize}
\item[(1)] If $\dim A \leq 2$, then $\dim P_V(A) \geq \dim A$ for almost all $V\in G(n+1,m)$.
\item[(2)] If $\dim_E A \leq 1$, then $\dim P_V(A) =2\dim_E P_V(A) =2\dim_E A \geq \dim A$ for almost all $V\in G(n+1,m)$.
\item[(3)] If $\dim A  > m
+1$, then $\mathcal L^m(P_V(A))>0$ for almost all $V\in G(n+1,m)$. 
\end{itemize}
\end{thm}

The case $\dim A > m+1$ is quite easy by the dimension comparison of  Section \ref{dimcomp} and Theorem \ref{Marstrand}. Here is the proof:

$$\dim A >m+1 \implies \dim_{E} A >m \implies \mathcal L^m(P_V(A))>0$$ 
for almost all $V\in G(n+1,m)$.

The condition $\dim A  > m+1$ is clearly sharp. We believe that $\dim P_V(A) \geq \dim A$ for almost all $V\in G(n+1,m)$ should always hold when $\dim A\leq m+1$. 

The proofs for $m=1$ are very easy, based on the dimension comparison and Euclidean results. The proof of (1) for $m=2, 2<\dim A \leq 3,$ in Theorem \ref{projn=2} uses the Fourier transform. The other cases are done by geometric arguments. I give a few more details. I only discuss the proof of the case $m=2$ of Theorem \ref{projn=2}(1). The proofs of (1) and (2)  of Theorem \ref{projplanesint} use similar ideas.

'Almost all $V\in G(3,m)$' refers to the orthogonally invariant measure on $G(3,m)$. But as the parabolic metric is not orthogonally invariant, it is better to use a different, but equivalent, measure. 
Almost every $V\in G(3,2)$ intersects $H_2=\{(x,0):x\in \R^2\}$ in a line $\{ue:u\in\R\}\subset H_2, e\in S^2\cap H_2$. So up to measure zero $G(3,2)$ can be identified with  (here $e^{\perp}\subset\R^{3}$),
  $$G=\{(e,e'):e \in S^2\cap H_2, e'\in e^{\perp}\cap S^2\},$$
Let $\sigma^1$ denote the length measure on a circle and let $\lambda_{3,2}$ be the  measure on $G$ defined for Borel sets $E\subset G$ by
\begin{equation*}\label{lambda}
    \lambda_{3,2}(E)=\int_{S^2\cap H_2} \sigma^1(\{e'\in e^{\perp}\cap S^2:(e,e')\in E\})\,d\sigma^1e.\end{equation*} 
Then $\lambda_{3,2}$ has the same null-sets as the standard measure on $G(3,2)$. 

The projection onto the plane spanned by $(e,e')$ is given by
    $$P_{e,e'}(p)=(e\cdot p)e+(e'\cdot p)e',\ p\in\mathbb{P}^n.$$
%By \eqref{G-H}, given $0<c<1$, it suffices to consider $P_{W,e}$ with $(W,e)\in G_c$.
Let $0<c<1$.  Writing $e'=(e'_1,e'_2), e'_1\in H_2, e'_2\in\R,$ it suffices to consider 
$$(e,e')\in G_c = \{(e,e')\in G:|e'_1|>c, |e'_2|>c\}.$$
Then one can check that for $(e,e')\in G_c$,\ $\|P_{e,e'}(p)\|<\delta$ implies that 
$|(e\cdot p)e|\lesssim\delta$ and $|e'\cdot p|\lesssim\delta^2$. This can be used to prove

 \begin{equation}\label{lambda}
\lambda_{3,2}(\{(e,e')\in G_c:\|P_{e,e'}(p)\|<\delta\})\lesssim_{\epsilon}\delta^{2-\epsilon}|p|^{-1}.\end{equation}
%begin{equation}
%\lambda_{3,m}(\{(W,e)\in G_c:\|P_{W,e}(p)\|<\delta\})\lesssim_{\epsilon}\delta^{2-\epsilon}\|p\|^{-2}.\end{equation*}
%The argument is divided into subcases, with $p=(x,t)$:
%\begin{itemize}
%    \item [(1)] $|p|>2\delta,$
%    \item[(2)] $|p|<\delta^2,$ 
%    \item[(3)] $\delta^2\leq |x|\leq 2\delta, \delta^3\leq |t|\leq \delta$,
%    \item[(4)] $\delta^2\leq |x|\leq 2\delta,  |t| < \delta^3,$
    %\item[(5)] $\delta^2\leq |x|\leq 2\delta,  |t| < \delta^3, 2\leq m \leq n-2.$
%\end{itemize}
If $0<s<s'<2$ and $\mu$ is a Borel probability measure on $A$ with finite energy $s'$-energy $I_{s'}(\mu)=\iint\|p-q\|^{-s'}\,d\mu q\,d\mu p$, \eqref{lambda} leads to

\begin{equation*}
    \int_{G_c} I_s(P_{e,e'\sharp}\mu)\,d\lambda_{3,2}(e,e') \lesssim
   1+I_{s'}(\mu)<\infty.
    \end{equation*}
The case  $m=2,\ \dim A \leq 2,$ in Theorem \ref{projn=2}(1) follows from this by the energy characterization of Hausdorff dimension, see, for example, \cite[Chapter 8]{Mat95}. 
    
The proof of the case $2<\dim A \leq 3$ uses the Fourier transform. Recall that in the Euclidean case for the Riesz kernels $k_s(x)=|x|^{-s}, x\in \R^n, 0<s<n,$
$$\widehat{k_s}=c(n,s)k_{n-s}.$$ 
This gives by Plancherel's theorem,
 \begin{equation}\label{I_s} 
 I_{s,E}(\mu)=c(n,s)\int |x|^{s-n}|\widehat{\mu}(x)|^2\,dx.\end{equation}
Let
    $$K_{s}(x,t)=(|x|^4+|t|^2)^{-s/4}, (x,t)\in \mathbb{P}^1=\R\times\R.$$
Then for $1<s<3$, the distributional Fourier transform of 
$K_{s}$ is a non-negative function bounded by $K_{3-s}$. 
Harris proved this in \cite{Har23} with applications to projections in Heisenberg groups. This gives something like \eqref{I_s}, first to measures in $\p^1$ and then for projections on generic 2-planes of measures in $\p^2$. Using this one can complete the proof with a fair amount of further work based on several dyadic decompositions of both the frequency and the physical space.

\section{A parabolic Marstrand density theorem}

Chousionis and Tyson proved in \cite{CT15} the following:

\begin{thm}\label{mardens}
Let $0<s<n+2$ and let $\mu$ be a Borel measure on $\p^n$. If the density
$$0<\lim_{r\to 0}r^{-s}\mu(B(p,r))<\infty$$
exists for $\mu$ almost all $p\in\p^n$, then $s$ is an integer.
\end{thm}

In Euclidean spaces this was proved by Marstrand in \cite{Mar64}. Kirchheim and Preiss gave a different proof in \cite{KP02}. Chousionis and Tyson actually proved the theorem in the Heisenberg group $\Ho^n$, but since $\p^n\subset\Ho^n$, Theorem \ref{mardens} follows. Their proof is based on that of Kirchheim and Preiss.

\vspace{1cm}
\begin{footnotesize}
{\sc Department of Mathematics and Statistics,
P.O. Box 68,  FI-00014 University of Helsinki, Finland,}\\
\emph{E-mail address:} 
\verb"pertti.mattila@helsinki.fi" 

\end{footnotesize}

\end{document}